\documentclass{amsart}
\usepackage{mathtools,amssymb}
\mathtoolsset{showonlyrefs}
\usepackage[a4paper,margin=2.7cm]{geometry}
\usepackage{graphicx}
\usepackage{placeins}
\usepackage{hyperref}

\def \R{\mathbb R}
\def \C{\mathbb C}
\def \N{\mathbb N}
\def \Z{\mathbb Z}
\def \B{\mathbb B}
\newcommand{\id}{\operatorname{id}}
\def \im{\operatorname{Im}}
\newcommand{\Ker}{\operatorname{Ker}}

\newtheorem{theorem}{Theorem}
\newtheorem{lemma}[theorem]{Lemma}
\newtheorem{proposition}[theorem]{Proposition}
\newtheorem{corollary}[theorem]{Corollary}
\theoremstyle{remark}
\newtheorem{remark}[theorem]{Remark}

\title[Counterexamples at rational angles]{Counterexamples to the Barker--Larman problem in dimension $4$ at rational angles}
\author{J. Haddad}

\begin{document}

\begin{abstract}
The Barker--Larman problem asks whether a convex body containing the unit ball, all of whose hyperplane sections
tangent to the unit ball have the same volume $\lambda$, must be a Euclidean ball. In \cite{H} an approximate counterexample in dimension $4$ was
constructed as a perturbation of the ball of radius $2$, whose sections have volume $\lambda = \frac{4\pi}3\tan(\alpha)^3$,
where $\alpha = \frac\pi3$. It was conjectured there that the same
construction works for every angle $\alpha = \frac{p\pi}{q}$ with $q$ odd. We prove that the construction does work
for all of these angles. For every $\alpha = \frac{p\pi}q$ with $\gcd(p,q)=1$, $q\geq3$ odd and
$0<\alpha<\frac\pi2$, and for every $N\in\N$, we construct a one-parameter family of symmetric convex bodies of
revolution in $\R^4$, bifurcating from the ball of radius $\cos(\alpha)^{-1}$, whose hyperplane sections tangent to
the unit ball have volumes that are constant up to an error of order $N+1$ in the parameter, while the difference
between the outradius and the inradius grows linearly. Following the method of \cite{H2}, we also prove, with a
computer-assisted argument, that exact counterexamples exist for $\alpha = \frac\pi5, \frac{2\pi}5, \frac\pi7$.

Together with \cite{H2}, where a counterexample is obtained from
the case $\alpha = \frac\pi3$, and \cite{HR}, where a positive answer is proved for symmetric convex bodies
of revolution when $\lambda$ belongs to a set defined by Diophantine conditions, this suggests that the
Barker--Larman problem in dimension $4$ is remarkably unstable: whether there are solutions other than balls
depends on $\lambda$ in a very irregular way.
\end{abstract}

\maketitle

\section{Introduction}

The Barker--Larman problem asks the following. Let $K\subseteq\R^n$ be a convex body containing the unit ball
$\B_n$ in its interior, such that every hyperplane $H$ tangent to $\B_n$ satisfies
\[
	|K\cap H|_{n-1} = \lambda
\]
for a fixed $\lambda>0$, where $|\cdot|_{n-1}$ denotes the $(n-1)$-dimensional volume. Must $K$ be a Euclidean ball? We refer to the introduction of \cite{H} for the history
of the problem and the known results. In dimension $4$, Haddad and Ryabogin \cite{HR} proved a positive answer for
symmetric convex bodies of revolution when $\lambda$ belongs to a set defined by Diophantine conditions. Writing
\[
	\alpha = \arctan\left(\left(\frac{3\lambda}{4\pi}\right)^{1/3}\right),
\]
so that $\lambda = \frac{4\pi}3\tan(\alpha)^3$ is the volume of the sections of the ball of radius
$\cos(\alpha)^{-1}$, those results cover the values of $\lambda$ for which $\frac\alpha\pi$ is steadily approximable by
rationals (see \cite[Definition 8]{HR}). In \cite{H} the opposite situation $\alpha = \frac\pi3$ was studied, and an approximate counterexample
was constructed. It was conjectured in \cite[Section 6.2]{H} that the same happens for every $\alpha = \frac{p\pi}q$
with $q$ odd. In this paper we prove that the construction of \cite{H} goes through for all such angles.

Throughout the paper, $p$ and $q$ are positive integers with
\[
	\gcd(p,q)=1,\qquad q \geq 3 \text{ odd}, \qquad 2p < q,
\]
and
\[
	\alpha = \frac{p\pi}{q},\qquad \lambda_0 = \frac{4\pi}{3}\tan(\alpha)^3 .
\]
The condition $2p<q$ is equivalent to $0<\alpha<\frac\pi2$.
For a convex body of revolution $K\subseteq\R^4$, let $A_K(x)$ be the $3$-dimensional volume of the section of $K$
by a hyperplane tangent to $\B_4$ whose normal makes angle $x$ with the axis of revolution, and let $R(K)$ and
$r(K)$ be the outradius and the inradius of $K$.

\begin{theorem}\label{thm_main}
For every $N\in\N$ there exist $r_N>0$ and a one-parameter family of symmetric convex bodies of revolution
$K_{\lambda,N}\subseteq\R^4$, $\lambda\in(\lambda_0-r_N,\lambda_0+r_N)$, containing $\B_4$ in their interior, such
that
\begin{enumerate}
\item $\displaystyle |\lambda - A_{K_{\lambda,N}}(x)| \leq c\left|\frac{\lambda-\lambda_0}{r_N}\right|^{N+1}$ for all
	$x\in(0,\pi)$,
\item $|R(K_{\lambda,N}) - r(K_{\lambda,N})| \geq c\,|\lambda-\lambda_0|$,
\item $K_{\lambda_0,N}$ is the Euclidean ball of radius $\cos(\alpha)^{-1}$,
\end{enumerate}
where $c>0$ depends only on $\alpha$.
\end{theorem}

For $\alpha = \frac\pi3$ this is \cite[Theorem 1]{H}. As in \cite{H}, the bodies $K_{\lambda,N}$ come from the
truncation at order $N$ of a formal power series
\begin{equation}\label{eq_series}
	h_\lambda(t) = t - \alpha + \sum_{n\geq1}\frac{(\lambda-\lambda_0)^n}{n!}\varphi_n(t).
\end{equation}
Whether this series converges is left open. However, a counterexample to the Barker--Larman problem was obtained in \cite{H2} by evaluating the truncated
series for $\alpha = \frac\pi3$ at a parameter far from $\lambda_0$ and proving, with a computer-assisted a posteriori
argument, that a true solution lies nearby. In Section~\ref{sec_counterexamples} we apply the same method to
$\alpha = \frac\pi5, \frac{2\pi}5, \frac\pi7$, and obtain counterexamples at these angles too.

What we do here is carry out the linear algebra of \cite{H} for general $p$ and $q$.
The first differential $W'(h_0)$ of the area operator at the ball is diagonal in a suitable basis, its kernel is
nontrivial exactly when $q$ is odd (for $\alpha = \frac{p\pi}q$ with $\gcd(p,q) = 1$), and the projection $\Pi$ onto
a complement of its range interacts with the second differential through a single identity (Lemma~\ref{lem_PiW2}). From this we obtain the first-order term
$\varphi_1$ of the branch (and the fact that there is exactly one bifurcating branch), a closed formula for the
second differential on the kernel, and the invertibility of the linear system \eqref{eq_main_system} solved at each
order, which in \cite{H} was equation (17) and the matrices $M_{3n}$.

The paper is organized as in \cite{H}. Section~\ref{sec_param} recalls the parametrization and the area equation.
Section~\ref{sec_W} introduces the operator $W$ and computes its differentials at the ball. Section~\ref{sec_approx}
constructs the approximate solutions, and Section~\ref{sec_examples} shows them for $\alpha = \frac\pi3, \frac\pi5,
\frac{2\pi}5, \frac\pi7$. Section~\ref{sec_error} contains the error estimates and the proof of
Theorem~\ref{thm_main}. Section~\ref{sec_remarks} contains remarks.

Even for $\alpha = \frac\pi3$, the results of this paper give a clearer picture than \cite{H}, because the linear
operators involved are computed with formulas that do not depend on Fourier expansions: Theorem~\ref{thm_nth}
expresses every differential $W^{(n)}(h_0)$ through the operator $Q_\alpha$ and the functions $c_j$, the projection
$\Pi$ is an alternating average of translates, and the right inverse $L$ of $W'(h_0)$ (Proposition~\ref{prop_M}) is
a weighted sum of translates.

\paragraph{Use of an AI system.} This work was carried out with the assistance of the AI system Claude Opus 5.5
(Anthropic), which did the computations, wrote the programs and drafted the manuscript. The author takes full
responsibility for the content of this paper.

\section{Sections of a convex body of revolution}\label{sec_param}

We use the parametrization of \cite[Section 2]{H} without changes, and we only recall what is needed.

A symmetric convex body of revolution $K\subseteq\R^4$ is determined by a planar curve. Let $h = \id_\R - \psi$,
where $\psi$ is even, $\pi$-periodic, takes values in $(0,\frac\pi2)$ and satisfies $\psi'<1$ (when $\psi$ is a trigonometric
polynomial, this means that $h\in\id_\R + U$, with $U$ as in \eqref{eq_U}, and $0 < t-h(t) < \frac\pi2$). Then $h$ is an increasing diffeomorphism of $\R$ with
$h(t+\pi) = h(t)+\pi$.
The curve is
\[
	t\mapsto \frac{1}{\cos(t-h(t))}\,(\cos(t),\sin(t)),
\]
so the radial function of the profile of $K$ is $\rho(t) = \cos(t-h(t))^{-1}$. By \cite[Lemma 1(f)]{H}, if
$t-h(t) = \alpha + \varphi(t)$ with $\varphi$ small in $C^2$, this curve bounds a symmetric convex body of
revolution close to the ball of radius $\cos(\alpha)^{-1}$, containing $\B_4$ in its interior.

The area equation is the following. With $a(x) = \tan(h^{-1}(x)-x)$,
\begin{equation}\label{eq_area}
	\frac{d}{dx}\bigl(\sin(x)A_K(x)\bigr) = \pi\sin(x)(a(x)^2-a(-x)^2) + \frac{2\pi}3\cos(x)(a(x)^3+a(-x)^3)
\end{equation}
for $x\in(0,\pi)$; see \cite[Equation (6)]{HR} and \cite[Equation (6)]{H}. In particular, if $A_K$ is constant equal
to $\lambda$, the right-hand side of \eqref{eq_area} is $\lambda\cos(x)$.

The right-hand side of \eqref{eq_area} defines the non-linear operator $W$ of Section~\ref{sec_W}.

\section{The non-linear operator $W$}\label{sec_W}

Let
\begin{align}
	X &= \{\varphi : \R\to\R \text{ trigonometric polynomial} : \varphi(t+\pi) = \varphi(t),\ \varphi(-t) = \varphi(t)\},\label{eq_X}\\
	U &= \Bigl\{\varphi \in X: 1+\varphi'(t) > 0,\ |\varphi(t)|<\frac\pi2\Bigr\},\label{eq_U}\\
	Y &= \{\varphi \in C^\infty(\R,\R) : \varphi(x+\pi) = -\varphi(x),\ \varphi(-x) = \varphi(x)\},
\end{align}
The operator of this paper is
\[
	W: \id_\R + U \subseteq \id_\R + X \to Y,
\]
\begin{equation}\label{eq_W}
\begin{gathered}
	W(h)(x) = \pi \sin(x)(a(x)^2-a(-x)^2) + \frac {2 \pi}3 \cos(x)(a(x)^3+a(-x)^3),\\
	a(x) = \tan(h^{-1}(x) - x),
\end{gathered}
\end{equation}
For $h = \id_\R+\varphi$ with $\varphi\in U$, $h$ is an increasing diffeomorphism of $\R$ and
$h^{-1}(x)-x = -\varphi(h^{-1}(x))$, so $|h^{-1}(x)-x|\leq\max|\varphi|<\frac\pi2$ and $W(h)$ is defined. The expression \eqref{eq_W} is unchanged when $x$ is
replaced by $-x$ (the roles of $a(x)$ and $a(-x)$ are exchanged), so $W(h)$ is even. For $h\in\id_\R+U$ we have
$h(t+\pi) = h(t)+\pi$, hence $h^{-1}(x+\pi) = h^{-1}(x)+\pi$ and $a(x+\pi) = a(x)$, so $W(h)$ is $\pi$-antiperiodic.
Thus $W(h)\in Y$. In general $W(h)$ is not a trigonometric polynomial, which is why $Y$ consists of smooth
functions; however, the differentials of $W$ at $h_0$ map $X$ into the trigonometric polynomials in $Y$
(Theorem~\ref{thm_nth}). The functions $\cos(2nt)$, $n\geq0$, form a basis of $X$, and the trigonometric
polynomials in $Y$ are the finite combinations of the functions $\cos((2n+1)x)$, $n\geq0$.

For a $2\pi$-periodic trigonometric polynomial $v$ we write $\hat v[n]$ for the coefficient of $e^{int}$, so that
$v(t) = \sum_{n\in\Z}\hat v[n]e^{int}$. If $v$ is even we write $\hat v_{\cos}[n]$ for the coefficient of
$\cos(nt)$, and if $v$ is odd we write $\hat v_{\sin}[n]$ for the coefficient of $\sin(nt)$:
\begin{alignat*}{2}
	&v \text{ even:}\quad & v(t) &= \sum_{n\geq0}\hat v_{\cos}[n]\cos(nt),\qquad \hat v_{\cos}[0] = \hat v[0],\quad \hat v_{\cos}[n] = 2\hat v[n]\ (n\geq1),\\
	&v \text{ odd:}\quad & v(t) &= \sum_{n\geq1}\hat v_{\sin}[n]\sin(nt),\qquad \hat v_{\sin}[n] = 2i\,\hat v[n]\ (n\geq1).
\end{alignat*}
If $v$ is $\pi$-antiperiodic, then $\hat v[n] = 0$ for every even $n$.
The functions in $X$, $U$ and $Y$ are real-valued. The linear operators used below (translations, $Q_\alpha$, $\Pi$,
$L$, and the differentials $W^{(n)}(h_0)$, by Theorem~\ref{thm_nth}) are given by formulas with real coefficients,
so they extend complex-linearly to complex-valued trigonometric polynomials, and they map real functions to real
functions. We use this extension when we apply them to $e^{imx}$. The identities obtained in this way for real
functions follow by taking real parts.
By \eqref{eq_area} the equation $A_K\equiv\lambda$ becomes
\[
	W(h)(x) = \lambda\cos(x).
\]
The base point is $h_0 = \id_\R-\alpha$, that is, $h_0(t) = t-\alpha$, which corresponds to the ball of radius
$\cos(\alpha)^{-1}$. Here $h_0^{-1}(x) - x = \alpha$ and $h_0^{-1}(-x)+x = \alpha$, so
\[
	W(h_0)(x) = \frac{4\pi}{3}\tan(\alpha)^3\cos(x) = \lambda_0\cos(x).
\]

\subsection{Approximation and differentials}

As in \cite[Section 3.1]{H}, we work only with trigonometric polynomials, which is why $X$ consists of
trigonometric polynomials. For $h\in\id_\R+U$ and $v_1,\dots,v_n\in X$, the $n$-th differential of $W$ at $h$ is
\[
	W^{(n)}(h)[v_1,\dots,v_n](x) = \frac{\partial^n}{\partial t_1\cdots\partial t_n}
	W(h + t_1v_1 + \dots + t_nv_n)(x)\Big|_{t_1=\dots=t_n=0}.
\]
These derivatives exist: for fixed $x$, the number $y = (h + t_1v_1+\dots+t_nv_n)^{-1}(x)$ is the solution of
$h(y) + t_1v_1(y)+\dots+t_nv_n(y) = x$, the left-hand side is $C^\infty$ in $(y,t_1,\dots,t_n)$ and has positive
derivative in $y$ at $t=0$, so by the implicit function theorem $y$ is a $C^\infty$ function of
$(t_1,\dots,t_n)$ near $0$; and $\tan$ is $C^\infty$ away from $\pm\frac\pi2$. The differential
$W^{(n)}(h)$ is a symmetric multilinear operator in $v_1,\dots,v_n$.

We look for a formal solution \eqref{eq_series} of $W(h_\lambda)(x) = \lambda\cos(x)$, where $\varphi_n\in X$. Let
\[
	\kappa_N(x) = \frac{\partial^N}{\partial\lambda^N}W(h_\lambda)(x)\Big|_{\lambda=\lambda_0}.
\]
The terms of \eqref{eq_series} with $n>N$ are of order $(\lambda-\lambda_0)^{N+1}$, so $\kappa_N$ only depends on
$\varphi_1,\dots,\varphi_N$, and it can be computed with the sum in \eqref{eq_series} truncated at $n = N$. Then
$h_\lambda - \id_\R$ is a trigonometric polynomial that depends polynomially on $\lambda$, and the computation takes place
in the finite-dimensional space spanned by $\varphi_1,\dots,\varphi_N$. Write
$u(\lambda) = \sum_{k=1}^N\frac{(\lambda-\lambda_0)^k}{k!}\varphi_k$. By Taylor's theorem in finitely many variables,
\[
	W(h_0 + u(\lambda))(x) = \sum_{m=0}^N\frac1{m!}W^{(m)}(h_0)[u(\lambda),\dots,u(\lambda)](x) + O\bigl((\lambda-\lambda_0)^{N+1}\bigr),
\]
which is a finite sum. Expanding $W^{(m)}(h_0)[u(\lambda),\dots,u(\lambda)]$ by multilinearity and taking $N!$ times the
coefficient of $(\lambda-\lambda_0)^N$ gives the Fa\`a di Bruno formula
\begin{equation}\label{eq_kappa}
	\kappa_N = N!\sum_{m=1}^N\frac1{m!}\sum_{\substack{k_1,\dots,k_m\geq1\\ k_1+\dots+k_m = N}}
	\frac{W^{(m)}(h_0)[\varphi_{k_1},\dots,\varphi_{k_m}]}{k_1!\cdots k_m!}.
\end{equation}
Grouping the ordered tuples $(k_1,\dots,k_m)$ according to how many times each value
appears gives an equivalent formula with multinomial coefficients. For instance
\[
	\kappa_1 = W'(h_0)[\varphi_1],\qquad
	\kappa_2 = W''(h_0)[\varphi_1,\varphi_1] + W'(h_0)[\varphi_2],
\]
\[
	\kappa_3 = W'''(h_0)[\varphi_1,\varphi_1,\varphi_1] + 3W''(h_0)[\varphi_1,\varphi_2] + W'(h_0)[\varphi_3].
\]
The equation $W(h_\lambda)(x) = \lambda\cos(x)$ holds to every order in $\lambda-\lambda_0$ if and
only if
\begin{equation}\label{eq_kappa_conditions}
	\kappa_1(x) = \cos(x),\qquad \kappa_N = 0\quad(N\geq2).
\end{equation}

\begin{lemma}\label{lem_kappa_structure}
For $N\geq2$,
\[
	\kappa_{N+1} = W'(h_0)[\varphi_{N+1}] + (N+1)\,W''(h_0)[\varphi_1,\varphi_N] + A_{N+1},
\]
where $A_{N+1}$ depends only on $\varphi_1,\dots,\varphi_{N-1}$.
\end{lemma}

\begin{proof}
In \eqref{eq_kappa} with $N+1$ in place of $N$, a tuple with any $k_i$ equal to $N+1$ has $m=1$, and gives
$W'(h_0)[\varphi_{N+1}]$. A tuple with any $k_i$ equal to $N$ has $m=2$ and is $(1,N)$ or $(N,1)$; these two tuples give
$(N+1)!\,\frac{1}{2!}\,\frac{2}{1!\,N!}\,W''(h_0)[\varphi_1,\varphi_N] = (N+1)W''(h_0)[\varphi_1,\varphi_N]$, since
$W''(h_0)$ is symmetric. Every other tuple has all $k_i\leq N-1$.
\end{proof}

We now compute the differentials of $W$ at $h_0$. For $i\in\{2,3\}$ and $j \geq 1$ let
\[
	a_{i,j}=\frac{d^j}{dx^j}\,\tan(x)^i\Big|_{x=\alpha},\qquad
	c_j(x) = \pi a_{2,j}\sin (x - \alpha) + \frac {2\pi} 3 a_{3,j}\cos(x - \alpha),
\]
so that $c_j(\alpha + x) = \pi a_{2,j}\sin(x)+\frac {2\pi} 3 a_{3,j}\cos(x)$ and
$c_j(\alpha - x) = -\pi a_{2,j}\sin(x)+\frac {2\pi} 3 a_{3,j}\cos(x)$. Let
\[
	Q_\alpha[f](x) = f(\alpha + x) + f(\alpha - x).
\]

\begin{lemma}[Lagrange inversion]\label{lem_lagrange}
Let $a\in\C$, $\delta>0$, let $g(z)$ and $f(z)$ be holomorphic functions on a neighborhood of the disc $|z-a|\leq\delta$, and
let $s\in\C$ with
\[
	\theta = \frac{|s|}{\delta}\sup_{|z-a|\leq\delta}|g(z)| < 1.
\]
The equation $\zeta = a+s\,g(\zeta)$ has exactly one solution $\zeta(s)$ in the disc $|z-a|<\delta$, and
\[
	f(\zeta(s))=f(a)+\sum_{m\geq1}\frac{s^m}{m!}\,\frac{d^{m-1}}{dz^{m-1}}\Bigl[g(z)^m f'(z)\Bigr]\Big|_{z=a},
\]
where the $m$-th term is bounded in absolute value by $\frac\delta m\,\theta^m\sup_{|z-a|\leq\delta}|f'(z)|$.
\end{lemma}

\begin{proof}
The formula is classical (see \cite[Section 7.32]{WW}); we include the proof because we need the bound. On
$|z-a| = \delta$ we have $|s\,g(z)|\leq\theta\delta<|z-a|$, so by Rouch\'e's theorem $z\mapsto z-a-s\,g(z)$ has
exactly one zero $\zeta(s)$ in the disc, and it is simple. By the residue theorem,
\begin{equation}\label{eq_residue}
	f(\zeta(s))=\frac1{2\pi i}\oint_{|z-a|=\delta}\frac{f(z)\,(1-s\,g'(z))}{z-a-s\,g(z)}\,dz .
\end{equation}
On the contour $|s\,g(z)|\leq\theta|z-a|$, so the series
\begin{equation}\label{eq_geom}
	\frac1{z-a-s\,g(z)}=\sum_{m\geq0}\frac{s^m g(z)^m}{(z-a)^{m+1}}
\end{equation}
converges uniformly there. Using \eqref{eq_geom} and the Cauchy formula, \eqref{eq_residue} becomes
\begin{align*}
	f(\zeta(s)) &= \sum_{m\geq0}\frac{s^m}{2\pi i}\oint_{|z-a|=\delta}\frac{f(z)g(z)^m}{(z-a)^{m+1}}\,dz
	-\sum_{m\geq0}\frac{s^{m+1}}{2\pi i}\oint_{|z-a|=\delta}\frac{f(z)g(z)^mg'(z)}{(z-a)^{m+1}}\,dz\\
	&= \sum_{m\geq0}\frac{s^m}{m!}\,\frac{d^m}{dz^m}\bigl[f(z)g(z)^m\bigr]\Big|_{z=a}
	-\sum_{m\geq0}\frac{s^{m+1}}{m!}\,\frac{d^m}{dz^m}\bigl[f(z)g(z)^mg'(z)\bigr]\Big|_{z=a}.
\end{align*}
Since $g^mg'=\frac{(g^{m+1})'}{m+1}$, the second sum is
\[
	\sum_{m\geq1}\frac{s^m}{m!}\,\frac{d^{m-1}}{dz^{m-1}}\bigl[f(z)(g(z)^m)'\bigr]\Big|_{z=a},
	\qquad\text{and}\qquad
	\frac{d^m}{dz^m}\bigl[f g^m\bigr]=\frac{d^{m-1}}{dz^{m-1}}\bigl[f'g^m+f(g^m)'\bigr].
\]
Subtracting, the terms containing $(g^m)'$ cancel, and what remains is the claimed formula. For the bound, the
Cauchy estimate $\frac1{k!}|F^{(k)}(a)|\leq\delta^{-k}\sup_{|z-a|=\delta}|F(z)|$ with $k=m-1$ and $F = g^mf'$ gives
\[
	\left|\frac{s^m}{m!}\,\frac{d^{m-1}}{dz^{m-1}}\Bigl[g(z)^m f'(z)\Bigr]\Big|_{z=a}\right|
	\leq \frac{|s|^m}{m}\,\delta^{1-m}\Bigl(\sup_{|z-a|\leq\delta}|g(z)|\Bigr)^m\sup_{|z-a|\leq\delta}|f'(z)|
	= \frac\delta m\,\theta^m\sup_{|z-a|\leq\delta}|f'(z)|. \qedhere
\]
\end{proof}

\begin{theorem}\label{thm_nth}
Let $n\geq1$ and let $v_1,\dots,v_n\in X$. Then
\begin{equation}
	\label{eq_W_main}
	W^{(n)}(h_0)[v_1,\dots,v_n](x)
	= (-1)^n\sum_{j=0}^{n-1}\binom{n-1}{j} Q_\alpha\left[c_{n-j} . (v_1\cdots v_n)^{(j)}\right](x).
\end{equation}
Here $c_{n-j} . (v_1\cdots v_n)^{(j)}$ denotes the product of the functions $c_{n-j}$ and $(v_1\cdots v_n)^{(j)}$,
and in the rest of the paper $f . g$ denotes the pointwise product of the functions $f$ and $g$.
\end{theorem}

\begin{proof}
\emph{Step 1.} Let $h = h_0 + v$, with $v$ small in $C^1$. The equation $h(t) = x$ is the same as
$t+v(t) = x+\alpha$, so $h^{-1}(x) = (\id_\R+v)^{-1}(x+\alpha)$ and $h^{-1}(-x) = (\id_\R+v)^{-1}(\alpha - x)$. Hence
\begin{align}
	h^{-1}(x) - x &= (\id_\R+v)^{-1}(\alpha+x) - (\alpha+x) + \alpha,\\
	h^{-1}(-x) + x &= (\id_\R+v)^{-1}(\alpha-x) - (\alpha-x) + \alpha .
\end{align}
Both have the form $(\id_\R+v)^{-1}(z) - z + \alpha$, evaluated at $z = \alpha+x$ and at $z = \alpha-x$.

\emph{Step 2.} Since $v$ is a trigonometric polynomial, it is entire. Let $\varepsilon$ be small. The point
$\zeta = (\id_\R+\varepsilon v)^{-1}(z)$ solves $\zeta = z + \varepsilon\,(-v)(\zeta)$. For a fixed parameter $b$,
apply Lemma~\ref{lem_lagrange} with $a = z$, $s = \varepsilon$, $g = -v$ and
$f(w) = \tan(w - b + \alpha)^i$:
\[
	\tan\bigl((\id_\R+\varepsilon v)^{-1}(z) - b + \alpha\bigr)^i = \tan(z-b+\alpha)^i
	+ \sum_{m\geq1}\frac{(-\varepsilon)^m}{m!}\,\frac{\partial^{m-1}}{\partial z^{m-1}}\Bigl[v(z)^m\,
	\frac{\partial}{\partial z}\bigl(\tan(z-b+\alpha)^i\bigr)\Bigr].
\]
By the Leibniz rule,
\[
	\frac{\partial^{m-1}}{\partial z^{m-1}}\Bigl[v(z)^m\,\frac{\partial}{\partial z}\bigl(\tan(z-b+\alpha)^i\bigr)\Bigr]
	= \sum_{j=0}^{m-1}\binom{m-1}{j}(v^m)^{(j)}(z)\,\frac{\partial^{m-j}}{\partial z^{m-j}}\bigl(\tan(z-b+\alpha)^i\bigr) .
\]
Now put $b = z$ (after differentiating). The last factor becomes $a_{i,m-j}$, and we obtain
\begin{equation}\label{eq_expansion}
	\tan\bigl((\id_\R+\varepsilon v)^{-1}(z) - z + \alpha\bigr)^i = \tan(\alpha)^i
	+ \sum_{m\geq1}\frac{(-\varepsilon)^m}{m!}\sum_{j=0}^{m-1}\binom{m-1}{j}(v^m)^{(j)}(z)\,a_{i,m-j}.
\end{equation}

\emph{Step 3.} By Step 1, $a(x) = \tan(h^{-1}(x)-x)$ with $h = h_0+\varepsilon v$ is the left-hand side of
\eqref{eq_expansion} with $i=1$ at $z = \alpha+x$, and $a(-x)$ is the same at $z = \alpha - x$. Insert
\eqref{eq_expansion} with $i=2,3$ in \eqref{eq_W}. The coefficient of $\tan(\cdot)^2$ at $z=\alpha+x$ is
$\pi\sin(x)$, at $z = \alpha-x$ it is $-\pi\sin(x)$, and the coefficients of $\tan(\cdot)^3$ are both
$\frac{2\pi}3\cos(x)$. Since $\pi a_{2,k}\sin(x) + \frac{2\pi}{3}a_{3,k}\cos(x) = c_k(\alpha+x)$ and
$-\pi a_{2,k}\sin(x) + \frac{2\pi}{3}a_{3,k}\cos(x) = c_k(\alpha-x)$ for every $k\geq1$, the coefficient of $\varepsilon^m$ in
$W(h_0+\varepsilon v)$ is
\begin{multline}\label{eq_Qm}
	\frac{(-1)^m}{m!}\sum_{j=0}^{m-1}\binom{m-1}{j}\Bigl(c_{m-j}(\alpha+x)\,(v^m)^{(j)}(\alpha+x)
	+ c_{m-j}(\alpha-x)\,(v^m)^{(j)}(\alpha-x)\Bigr)\\
	= \frac{(-1)^m}{m!}\sum_{j=0}^{m-1}\binom{m-1}{j}Q_\alpha\bigl[c_{m-j}.(v^m)^{(j)}\bigr](x).
\end{multline}

\emph{Step 4.} The coefficient \eqref{eq_Qm} is a homogeneous polynomial of degree $m$ in $v$: it depends on $v$
only through $v^m$, linearly. Take $v = \sum_{i=1}^n t_iv_i$ with $t\in\C^n$, $|t_i|\leq\rho$ for some $\rho>0$, and fix
$0<\delta<\frac14(\frac\pi2-\alpha)$. The $v_i$ are trigonometric polynomials, so $v$ is bounded on the strip
$|\mathrm{Im}(w)|\leq2\delta$, and we choose $\rho$ so that $|v|\leq\frac\delta2$ there. Let $z\in\R$ and $|b-z|\leq\delta$.
Lemma~\ref{lem_lagrange} applies with $a = z$, $s = \varepsilon = 1$, $g = -v$ and $f(w) = \tan(w-b+\alpha)^i$, which is
holomorphic on $|w-z|\leq\delta$ because $|w-b|\leq2\delta<\frac\pi2-\alpha$, and $\theta\leq\frac12$. For real $t$
the point $(\id_\R+v)^{-1}(z)$ is real and at distance $|v((\id_\R+v)^{-1}(z))|\leq\frac\delta2$ from $z$, so it is
the solution given by the lemma. The terms of \eqref{eq_expansion} (with $\varepsilon = 1$) are the terms of the
lemma at $b = z$; they are homogeneous polynomials of degree $m$ in $t$, bounded by $C2^{-m}$ with $C$ independent
of $z$ and $t$. Hence the series converges uniformly on $|t_i|\leq\rho$, its sum is holomorphic in $t$, and
$W(h_0+\sum_i t_iv_i)(x)$ is the sum over $m$ of the expressions \eqref{eq_Qm} (with $\varepsilon = 1$), and its derivatives at $t = 0$ are obtained term by term. The derivative
$\frac{\partial^n}{\partial t_1\cdots\partial t_n}$ at $t=0$ of $W(h_0+\sum_i t_iv_i)$ only sees the coefficient
$m=n$, and in it only the monomial $t_1\cdots t_n$ of $(\sum_i t_iv_i)^n$, which is $n!\,t_1\cdots t_n\,v_1\cdots v_n$.
This gives \eqref{eq_W_main}.
\end{proof}

\subsection{The first differential}

The proof of the next lemma is a direct computation.

\begin{lemma}\label{lem_c12}
The functions $c_1$ and $c_2$ defined before Lemma~\ref{lem_lagrange} are the following:
\begin{align}
	c_1(x) &= \frac{2\pi\sin(\alpha)}{\cos(\alpha)^4}\sin(x), \label{eq_c1}\\
	c_2(x) &= \frac{2\pi\sin(\alpha)}{\cos(\alpha)^4}\cos(x) + \frac{2\pi(1+3\sin(\alpha)^2)}{\cos(\alpha)^5}\sin(x). \label{eq_c2}
\end{align}
\end{lemma}

By \eqref{eq_W_main} with $n=1$ and \eqref{eq_c1},
\begin{equation}\label{eq_W_1}
	W'(h_0)[v](x) = -\frac{2\pi\sin(\alpha)}{\cos(\alpha)^4}\, Q_\alpha[\sin . v](x)
	= -\frac{2\pi\sin(\alpha)}{\cos(\alpha)^4}\Bigl( \sin(x+\alpha)v(x+\alpha) - \sin(x-\alpha)v(x - \alpha)\Bigr)
\end{equation}
for $v\in X$, because $\sin . v$ is odd. Since
$\sin(t)\cos(2jt) = \frac12\bigl(\sin((2j+1)t) - \sin((2j-1)t)\bigr)$, in the bases of $X$ and $Y$,
\begin{align}
	W'(h_0)[1](x) &= -\frac{4\pi\sin(\alpha)^2}{\cos(\alpha)^4}\cos(x),\\
	W'(h_0)[\cos(2jt)](x) &= -\frac{2\pi\sin(\alpha)}{\cos(\alpha)^4}\sin((2j+1)\alpha)\cos((2j+1)x)\notag\\
	&\quad + \frac{2\pi\sin(\alpha)}{\cos(\alpha)^4}\sin((2j-1)\alpha)\cos((2j-1)x)\qquad (j\geq1),
\end{align}
and, for every odd $m\geq1$, since $\frac{\sin(mt)}{\sin(t)} = \sum_{j=-(m-1)/2}^{(m-1)/2}\cos(2jt)$ is a
trigonometric polynomial in $X$,
\begin{equation}\label{eq_W_1_modes}
	W'(h_0)\left[\frac{\sin(mt)}{\sin(t)}\right](x) = -\frac{4\pi\sin(\alpha)}{\cos(\alpha)^4}\sin(m\alpha)\cos(mx).
\end{equation}
For $\alpha=\frac\pi3$, the formula for $W'(h_0)[\cos(2jt)]$ gives the table of $-\frac1{24\pi}W'(h_0)[\cos(2jt)]$
in \cite[Table (12)]{H}.

Let $S$ be the shift $S[f](x) = f(x+\frac\pi q)$, and
\[
	\Pi = \frac 1q \sum_{j=0}^{q-1} (-1)^j S^j .
\]
We use the following three elementary facts several times.

\begin{remark}\label{rem_facts}
Let $m$ be an integer.
\begin{enumerate}\renewcommand{\theenumi}{\roman{enumi}}\renewcommand{\labelenumi}{(\theenumi)}
\item\label{fact_sin} $\sin(m\alpha) = 0$ if and only if $q\mid m$. Indeed $m\alpha = \frac{mp}q\pi$ and $\gcd(p,q)=1$.
\item\label{fact_cos} If $m$ is odd and $q\mid m$, then $\frac mq$ is odd (because $m$ and $q$ are odd), so $\cos(m\alpha) = (-1)^{p\,m/q} = (-1)^p$.
\item\label{fact_Pi} For every $\pi$-antiperiodic trigonometric polynomial $f$,
	\[
		(\Pi[f])^{\wedge}[m] = \begin{cases}\hat f[m] & \text{if } q\mid m,\\ 0 & \text{if } q\nmid m.\end{cases}
	\]
	Indeed, both sides vanish for even $m$. For odd $m$, $\Pi[e^{im\,\cdot}](x) = \Bigl(\frac1q\sum_{j=0}^{q-1}\omega^j\Bigr)e^{imx}$ with
	$\omega = e^{i\pi(m+q)/q}$. Since $m+q$ is even, $\omega^q = 1$, and $\omega = 1$ if and only if $\frac{m+q}{q}$ is an
	even integer, that is, if and only if $q\mid m$. Consequently, for every $f\in Y$, $(\Pi[f])^{\wedge}_{\cos}[m] = \hat f_{\cos}[m]$ or $0$ according to whether
	$q\mid m$ or not, and the same holds with $\sin$ in place of $\cos$ for odd $\pi$-antiperiodic $f$. In particular
	$\Pi:Y\to Y$, $\Pi\circ\Pi = \Pi$, and $\Pi$ commutes with $\frac{d}{dx}$.
\end{enumerate}
\end{remark}

\subsection{Kernel and range of $W'(h_0)$}

Let
\begin{align*}
	K_0(t) &= \frac{\sin(qt)}{\sin(t)} = 1 + 2\sum_{j=1}^{(q-1)/2}\cos(2jt),\\
	K_n(t) &= K_0(t)\cos(2qnt) = \sum_{j=-(q-1)/2}^{(q-1)/2}\cos(2(qn+j)t)\qquad(n\geq1).
\end{align*}
For $q=3$ these are the generators $K_0(t) = 1 + 2\cos(2t)$ and $K_n(t) = \cos((6n-2)t)+\cos(6nt)+\cos((6n+2)t)$ of
\cite{H}.

In the next theorem we characterize the kernel and the range of $W'(h_0)$. Notice that if $q$ is even, then
$W'(h_0)$ is injective; this is why we assume in this paper that $q$ is odd.

\begin{theorem}\label{thm_ker}
\begin{enumerate}
\item $\Ker W'(h_0)$ is spanned by the functions $K_n$, $n\geq0$. Equivalently, $k\in\Ker W'(h_0)$ if and only if
	$\sin(t)k(t)$ is $\frac\pi q$-antiperiodic, if and only if $k(t) = K_0(t)r(t)$ with $r\in X$ and
	$\frac\pi q$-periodic.
\item The range of $W'(h_0)$ is spanned by the functions $\cos(mx)$ with $m$ odd and $q\nmid m$. That is,
	$\im W'(h_0)$ consists of the trigonometric polynomials in $Y\cap\Ker\Pi$.
\item Let $C\subseteq X$ be spanned by the functions $\frac{\sin(mt)}{\sin(t)}$ with $m$ odd and $q\nmid m$. Then
	$X = C\oplus\Ker W'(h_0)$, the kernel component of $v\in X$ is
	\[
		\frac{\Pi[\sin . v](t)}{\sin(t)},
	\]
	and $W'(h_0)$ is a bijection from $C$ onto $\im W'(h_0)$.
\end{enumerate}
\end{theorem}

\begin{proof}
The map $v\mapsto\sin . v$ is a bijection from $X$ onto the odd
$\pi$-antiperiodic trigonometric polynomials $g(x) = \sum_{m\text{ odd}}\hat g_{\sin}[m]\sin(mx)$; its inverse sends
$\sin(mt)$ to $\frac{\sin(mt)}{\sin(t)}$. Let $g = \sin . v$. By \eqref{eq_W_1_modes},
\begin{equation}\label{eq_W1_g}
	W'(h_0)[v](x) = -\frac{4\pi\sin(\alpha)}{\cos(\alpha)^4}\sum_{m\text{ odd}} \hat g_{\sin}[m]\sin(m\alpha)\cos(mx),
\end{equation}
which vanishes if and only if $\hat g_{\sin}[m] = 0$ for every odd $m$ with $q\nmid m$, by Remark~\ref{rem_facts}(\ref{fact_sin}). The odd
$\pi$-antiperiodic trigonometric polynomials $g$ with $\hat g_{\sin}[m] = 0$ for every $m$ with $q\nmid m$ are the
combinations of the functions $\sin((2n+1)qx)$, $n\geq0$, and they are spanned by
\[
	\sin(t)K_n(t) = \sin(qt)\cos(2qnt) = \frac12\bigl(\sin((2n+1)qt) - \sin((2n-1)qt)\bigr),\qquad n\geq0,
\]
since this system is triangular. This proves the first description in (1). For the second, by \eqref{eq_W_1}, $W'(h_0)[k](x)$ is a nonzero multiple of
$Q_\alpha[g](x) = g(x+\alpha) - g(x-\alpha)$, with $g(x) = \sin(x)k(x)$ odd. So $k\in\Ker W'(h_0)$ if and only if $g$ is
$2\alpha$-periodic. Since $g$ is also $2\pi$-periodic and $\gcd(p,q) = 1$, this holds if and only if $g$ is
$\frac{2\pi}q$-periodic. Since $q$ is odd, $\pi = \frac{q-1}2\cdot\frac{2\pi}q + \frac\pi q$, so a $\pi$-antiperiodic,
$\frac{2\pi}q$-periodic $g$ satisfies $g(x+\frac\pi q) = g(x+\pi) = -g(x)$; conversely, a $\frac\pi q$-antiperiodic
$g$ is $\frac{2\pi}q$-periodic. For the third, $k(t) = K_0(t)r(t)$ with
$r$ a combination of the functions $\cos(2qnt)$, which are exactly the elements of $X$ that are
$\frac\pi q$-periodic. Part (2) follows from \eqref{eq_W1_g}, together with Remark~\ref{rem_facts}(\ref{fact_sin}) and (\ref{fact_Pi}).

For (3), the functions $\frac{\sin(mt)}{\sin(t)}$, $m$ odd, form a basis of $X$, because $v\mapsto\sin . v$ is a
bijection onto the odd $\pi$-antiperiodic trigonometric polynomials. By (1), those with $q\mid m$ span
$\Ker W'(h_0)$, and by definition those with $q\nmid m$ span $C$; hence $X = C\oplus\Ker W'(h_0)$. If
$\sin(t)v(t) = \sum_{m\text{ odd}}b_m\sin(mt)$, the kernel component of $v$ is
$\sum_{q\mid m}b_m\frac{\sin(mt)}{\sin(t)} = \frac{\Pi[\sin . v](t)}{\sin(t)}$ by Remark~\ref{rem_facts}(\ref{fact_Pi}).
Finally, $W'(h_0)$ vanishes on the kernel, so $W'(h_0)(C) = W'(h_0)(X) = \im W'(h_0)$, and $W'(h_0)$ is injective on
$C$ because $C\cap\Ker W'(h_0) = \{0\}$.
\end{proof}

\subsection{A right inverse of $W'(h_0)$}

For a trigonometric polynomial $f\in Y$ define
\begin{equation}\label{eq_M}
	L[f](t) = -\frac{\cos(\alpha)^4}{2\pi q\sin(\alpha)\sin(t)}\sum_{k=0}^{q-1}\Bigl(k-\frac{q-1}2\Bigr)S^{(2k+1)p}[f](t).
\end{equation}

\begin{proposition}\label{prop_M}
$L[f]\in C$ and $W'(h_0)[L[f]] = f - \Pi[f]$ for every trigonometric polynomial $f\in Y$. Consequently, if such an
$f$ satisfies $\Pi[f] = 0$, the unique solution of $W'(h_0)[g] = f$ with $g\in C$ is $g = L[f]$.
\end{proposition}

\begin{proof}
By linearity it is enough to take $f(x) = \cos(mx)$ with $m$ odd. Let $\nu = e^{2im\alpha}$, so that $\nu^q = 1$,
and $\nu = 1$ if and only if $\sin(m\alpha) = 0$, that is, if and only if $q\mid m$
(Remark~\ref{rem_facts}(\ref{fact_sin})). Since $S^{(2k+1)p}[f](t) = f(t+(2k+1)\alpha)$,
\[
	\sum_{k=0}^{q-1}\Bigl(k-\frac{q-1}2\Bigr)\cos(m(t+(2k+1)\alpha))
	= \mathrm{Re}\Bigl(e^{im(t+\alpha)}\sum_{k=0}^{q-1}\Bigl(k-\frac{q-1}2\Bigr)\nu^k\Bigr).
\]

It is easy to prove that for $\nu\in\C$ with $\nu^q = 1$,
\[
	\sum_{k=0}^{q-1}\Bigl(k-\frac{q-1}2\Bigr)\nu^k = \begin{cases}0 & \text{if }\nu = 1,\\ \frac{q}{\nu-1} & \text{if }\nu\neq1.\end{cases}
\]
Therefore the sum above is $0$ if $q\mid m$, and otherwise it is
$\mathrm{Re}\bigl(\frac{q\,e^{im(t+\alpha)}}{e^{2im\alpha}-1}\bigr) = \mathrm{Re}\bigl(\frac{q\,e^{imt}}{2i\sin(m\alpha)}\bigr)
= \frac{q\sin(mt)}{2\sin(m\alpha)}$. Hence
\[
	L[\cos(m\,\cdot)](t) = \begin{cases} 0 & \text{if } q\mid m,\\[2pt]
	-\dfrac{\cos(\alpha)^4}{4\pi\sin(\alpha)\sin(m\alpha)}\,\dfrac{\sin(mt)}{\sin(t)} & \text{if } q\nmid m,\end{cases}
\]
and in both cases $L[\cos(m\,\cdot)]\in C$.
By \eqref{eq_W_1_modes}, $W'(h_0)[L[\cos(m\,\cdot)]](x) = \cos(mx)$ if $q\nmid m$ and $0$ if $q\mid m$, which is
$\cos(mx) - \Pi[\cos(m\,\cdot)](x)$ by Remark~\ref{rem_facts}(\ref{fact_Pi}). Uniqueness is Theorem~\ref{thm_ker}(3).
\end{proof}

\section{Approximation}\label{sec_approx}

\subsection{The second differential}

By \eqref{eq_W_main} with $n=2$ and Lemma~\ref{lem_c12}, since
$\sin(x)\frac{d}{dx}\bigl(v_1(x)v_2(x)\bigr) + \cos(x)v_1(x)v_2(x) = \frac{d}{dx}\bigl(\sin(x)v_1(x)v_2(x)\bigr)$,
\begin{equation}\label{eq_W_2}
	W''(h_0)[v_1,v_2] = Q_\alpha\left[\frac{2\pi\sin(\alpha)}{\cos(\alpha)^4}(\sin . v_1 . v_2)'
	+ \frac{2\pi(1+3\sin(\alpha)^2)}{\cos(\alpha)^5}\sin . v_1 . v_2\right].
\end{equation}
Let $g = \sin . v_1 . v_2$, which is an odd $\pi$-antiperiodic trigonometric polynomial. Since
$Q_\alpha[\cos(m\,\cdot)](x) = 2\cos(m\alpha)\cos(mx)$ and $Q_\alpha[\sin(m\,\cdot)](x) = 2\sin(m\alpha)\cos(mx)$,
\begin{equation}\label{eq_W_2_modes}
	W''(h_0)[v_1,v_2](x) = \sum_{m\text{ odd}}2\hat g_{\sin}[m]\left(\frac{2\pi\sin(\alpha)}{\cos(\alpha)^4}\, m\cos(m\alpha)
	+ \frac{2\pi(1+3\sin(\alpha)^2)}{\cos(\alpha)^5}\sin(m\alpha)\right)\cos(mx).
\end{equation}

\begin{lemma}\label{lem_PiW2}
For all $v_1,v_2\in X$,
\[
	\Pi\bigl[W''(h_0)[v_1,v_2]\bigr] = (-1)^p\,\frac{4\pi\sin(\alpha)}{\cos(\alpha)^4}\,\Pi[\sin . v_1 . v_2]' .
\]
\end{lemma}

\begin{proof}
Let $g = \sin . v_1 . v_2$. By \eqref{eq_W_2_modes} and Remark~\ref{rem_facts}(\ref{fact_Pi}), and since $\sin(m\alpha) = 0$ and
$\cos(m\alpha) = (-1)^p$ when $q\mid m$ (Remark~\ref{rem_facts}(\ref{fact_sin}) and (\ref{fact_cos})),
\begin{align*}
	\Pi\bigl[W''(h_0)[v_1,v_2]\bigr](x) &= \sum_{m\text{ odd},\ q\mid m}(-1)^p\frac{4\pi\sin(\alpha)}{\cos(\alpha)^4}\,m\,\hat g_{\sin}[m]\cos(mx)\\
	&= (-1)^p\frac{4\pi\sin(\alpha)}{\cos(\alpha)^4}\,\frac{d}{dx}\Bigl(\sum_{m\text{ odd},\ q\mid m}\hat g_{\sin}[m]\sin(mx)\Bigr).
\end{align*}
By Remark~\ref{rem_facts}(\ref{fact_Pi}), the last sum is $\Pi[g](x)$.
\end{proof}

\begin{lemma}\label{lem_mult}
Let $g$ be a $\pi$-antiperiodic trigonometric polynomial with $\hat g[m] = 0$ for every $m$ with $q\nmid m$, and let
$f(t) = \hat f_{\cos}[0] + \sum_{j=1}^{(q-1)/2}\hat f_{\cos}[2j]\cos(2jt)$. Then $\Pi[f . g](t) = \hat f_{\cos}[0]\,g(t)$.
\end{lemma}

\begin{proof}
For every $m$,
\[
	(f . g)^{\wedge}[m] = \hat f_{\cos}[0]\,\hat g[m] + \frac12\sum_{j=1}^{(q-1)/2}\hat f_{\cos}[2j]\bigl(\hat g[m-2j] + \hat g[m+2j]\bigr).
\]
If $q\mid m$ and $1\leq j\leq\frac{q-1}2$, then $q\nmid m\pm2j$ because $0<2j<q$, so $\hat g[m\pm2j] = 0$ and
$(f . g)^{\wedge}[m] = \hat f_{\cos}[0]\,\hat g[m]$. The function $f . g$ is $\pi$-antiperiodic, so by Remark~\ref{rem_facts}(\ref{fact_Pi}),
$(\Pi[f . g])^{\wedge}[m] = \hat f_{\cos}[0]\,\hat g[m]$ if $q\mid m$ and $(\Pi[f . g])^{\wedge}[m] = 0$ if $q\nmid m$. Since
$\hat g[m] = 0$ when $q\nmid m$, in both cases $(\Pi[f . g])^{\wedge}[m] = \hat f_{\cos}[0]\,\hat g[m]$.
\end{proof}

\subsection{The first order}

By Theorem~\ref{thm_ker} and \eqref{eq_W_1_modes} with $m=1$, the equation $\kappa_1(x) = W'(h_0)[\varphi_1](x) = \cos(x)$
has the solutions $\varphi_1 = w_1 + k_1$ with
\[
	w_1 = -\frac{\cos(\alpha)^4}{4\pi\sin(\alpha)^2},\qquad k_1\in\Ker W'(h_0).
\]

\subsection{The bifurcation point}

The second equation $\kappa_2 = W''(h_0)[\varphi_1,\varphi_1] + W'(h_0)[\varphi_2] = 0$ has a solution $\varphi_2$ if
and only if $W''(h_0)[\varphi_1,\varphi_1]\in\im W'(h_0)$, that is, by Theorem~\ref{thm_ker}(2), if and only if
$\Pi[W''(h_0)[\varphi_1,\varphi_1]] = 0$. This determines $k_1$.

\begin{theorem}\label{thm_phi1}
The equation $\Pi\bigl[W''(h_0)[w_1+k_1,w_1+k_1]\bigr] = 0$, with $k_1\in\Ker W'(h_0)$, has exactly two solutions:
$k_1 = 0$, which gives the first-order term $\varphi_1^{(\mathrm{trivial})} = w_1$ of the trivial branch of balls
$h_\lambda^{(\mathrm{trivial})}(t) = t - \arctan\bigl((\frac{3\lambda}{4\pi})^{1/3}\bigr)$, and
\[
	k_1 = \frac{\cos(\alpha)^4}{2\pi\sin(\alpha)^2}\,K_0.
\]
On the bifurcating branch,
\begin{equation}\label{eq_phi1}
	\varphi_1(t) = \frac{\cos(\alpha)^4}{4\pi\sin(\alpha)^2}\left(1 + 4\sum_{j=1}^{(q-1)/2}\cos(2jt)\right),
	\qquad
	\sin(t)\varphi_1(t) = \frac{\cos(\alpha)^4}{4\pi\sin(\alpha)^2}\bigl(2\sin(qt) - \sin(t)\bigr).
\end{equation}
\end{theorem}

\begin{proof}
By Theorem~\ref{thm_ker}(1), $k_1(t) = K_0(t)r(t)$ with $r\in X$ and $\frac\pi q$-periodic, so
$\sin(x)k_1(x) = \sin(qx)\,r(x)$ and
\[
	\sin(x)\bigl(w_1(x)+k_1(x)\bigr)^2 = w_1^2\sin(x) + 2w_1\sin(qx)\,r(x) + K_0(x)\sin(qx)\,r(x)^2 .
\]
Apply $\Pi$. By Remark~\ref{rem_facts}(\ref{fact_Pi}), $\Pi[\sin] = 0$. Since $r$ and
$r^2$ are even and $\frac\pi q$-periodic, we have
$r(t) = \sum_{n\geq0}\hat r_{\cos}[2qn]\cos(2qnt)$, and similarly for $r^2$;
with $\sin(qx)\cos(2qnx) = \frac12\bigl(\sin((2n+1)qx) - \sin((2n-1)qx)\bigr)$ this shows that
$g_1(x) = \sin(qx)\,r(x)$ and $g_2(x) = \sin(qx)\,r(x)^2$ are $\pi$-antiperiodic and satisfy $\hat g_1[m] = \hat g_2[m] = 0$ for every
$m$ with $q\nmid m$. By Remark~\ref{rem_facts}(\ref{fact_Pi}), $\Pi[g_1] = g_1$, and by Lemma~\ref{lem_mult} with $f = K_0$, whose constant term is
$1$, $\Pi[K_0\,g_2] = g_2$. Hence
\[
	\Pi\bigl[\sin . (w_1+k_1)^2\bigr](x) = 2w_1\sin(qx)\,r(x) + \sin(qx)\,r(x)^2 .
\]
By Lemma~\ref{lem_PiW2}, the equation becomes
\[
	\frac{d}{dx}\bigl(\sin(qx)\,r(x)\,(r(x)+2w_1)\bigr) = 0 .
\]
The function $\sin(qx)\,r(x)\,(r(x)+2w_1)$ is odd and constant, hence $0$. So $r(x)(r(x)+2w_1) = 0$ wherever
$\sin(qx)\neq0$, and by continuity everywhere. The closed sets $\{r = 0\}$ and $\{r = -2w_1\}$ are disjoint and
cover $\R$, which is connected, so either $r\equiv0$ or $r\equiv-2w_1 = \frac{\cos(\alpha)^4}{2\pi\sin(\alpha)^2}$. The formulas \eqref{eq_phi1} follow
from $\varphi_1(t) = w_1 - 2w_1K_0(t) = w_1(1-2K_0(t))$ and $\sin(t)K_0(t) = \sin(qt)$. Finally, with
$\tan(\alpha) = (\frac{3\lambda_0}{4\pi})^{1/3}$,
\[
	\varphi_1^{(\mathrm{trivial})} = -\frac{d}{d\lambda}\arctan\Bigl(\Bigl(\frac{3\lambda}{4\pi}\Bigr)^{1/3}\Bigr)\Big|_{\lambda=\lambda_0}
	= -\cos(\alpha)^2\,\frac{\tan(\alpha)}{3\lambda_0} = -\frac{\cos(\alpha)^4}{4\pi\sin(\alpha)^2} = w_1. \qedhere
\]
\end{proof}

For $k_1 = \mu K_0$ with $\mu\in\R$, the condition of Theorem~\ref{thm_phi1} reads
$\left(1 - \frac{2\pi\sin(\alpha)^2}{\cos(\alpha)^4}\mu\right)\mu = 0$. For $\alpha = \frac\pi3$ this is
$(1-24\pi\mu)\mu = 0$, and $\varphi_1(t) = -\frac1{48\pi} + \frac1{24\pi}(1+2\cos(2t))$, as in \cite{H}. From now
on $\varphi_1$ is given by \eqref{eq_phi1}.

\subsection{The second differential on the kernel}

\begin{theorem}\label{thm_W2K}
For $n\geq0$,
\begin{multline*}
	2\sin(\alpha)\,W''(h_0)[\varphi_1,K_n](x)
	= (-1)^pq\Bigl((2n+1)\cos((2n+1)qx) - (2n-1)\cos((2n-1)qx)\Bigr)\\
	+ 2\sum_{\substack{m\text{ odd},\ q\nmid m\\ 2(n-1)q+1\leq m\leq 2(n+1)q-1}}\operatorname{sign}(m-2nq)
	\Bigl(m\cos(m\alpha) + \frac{1+3\sin(\alpha)^2}{\sin(\alpha)\cos(\alpha)}\sin(m\alpha)\Bigr)\cos(mx).
\end{multline*}
For $n=0$ the terms $m$ and $-m$
of the sum are equal, so that
\[
	\sin(\alpha)\,W''(h_0)[\varphi_1,K_0](x) = (-1)^pq\cos(qx)
	+ 2\sum_{\substack{m\text{ odd},\ q\nmid m\\ 1\leq m\leq 2q-1}}
	\Bigl(m\cos(m\alpha) + \frac{1+3\sin(\alpha)^2}{\sin(\alpha)\cos(\alpha)}\sin(m\alpha)\Bigr)\cos(mx).
\]
\end{theorem}

\begin{proof}
By \eqref{eq_phi1}, $\varphi_1(t) = \frac{\cos(\alpha)^4}{4\pi\sin(\alpha)^2}\bigl(1+4\sum_{j=1}^{(q-1)/2}\cos(2jt)\bigr)$, and
for every $n\geq0$
\[
	\sin(t)K_n(t) = \sin(qt)\cos(2qnt) = \frac12\bigl(\sin((2n+1)qt) - \sin((2n-1)qt)\bigr).
\]
Using $\cos(2jt)\sin(mt) = \frac12\bigl(\sin((m+2j)t) + \sin((m-2j)t)\bigr)$, we get
\begin{multline*}
	\sin(x)\varphi_1(x)K_n(x) = \frac{\cos(\alpha)^4}{8\pi\sin(\alpha)^2}\sum_{\varepsilon_1=\pm1}\varepsilon_1\Biggl(\sin((2n+\varepsilon_1)qx)\\
	+ 2\sum_{\varepsilon_2=\pm1}\sum_{j=1}^{(q-1)/2}\sin(((2n+\varepsilon_1)q+2\varepsilon_2 j)x)\Biggr).
\end{multline*}
The numbers $(2n+1)q\pm2j$, $1\leq j\leq\frac{q-1}2$, are the odd integers $m$ with
$2nq<m<2(n+1)q$ and $q\nmid m$, and the numbers $(2n-1)q\pm2j$ are the odd integers $m$ with $2(n-1)q<m<2nq$
and $q\nmid m$, each appearing once. Hence
\begin{multline}\label{eq_sinphiK}
	\sin(x)\varphi_1(x)K_n(x) = \frac{\cos(\alpha)^4}{8\pi\sin(\alpha)^2}\Biggl(\sin((2n+1)qx) - \sin((2n-1)qx)\\
	+ 2\sum_{\substack{m\text{ odd},\ q\nmid m\\ 2(n-1)q+1\leq m\leq 2(n+1)q-1}}\operatorname{sign}(m-2nq)\sin(mx)\Biggr).
\end{multline}
The derivation of \eqref{eq_W_2_modes} only uses $Q_\alpha[\sin(m\,\cdot)](x) = 2\sin(m\alpha)\cos(mx)$ and
$\frac{d}{dx}\sin(mx) = m\cos(mx)$, which hold for every integer $m$. So \eqref{eq_W_2_modes} holds for any expression of
$g(x) = \sin(x)v_1(x)v_2(x)$ as a finite sum $\sum_m b_m\sin(mx)$, with $m$ odd, positive or negative, if
$\hat g_{\sin}[m]$ is replaced by $b_m$. We use the expression \eqref{eq_sinphiK}. For $m = (2n\pm1)q$ we have
$\sin(m\alpha) = 0$ and $\cos(m\alpha) = (-1)^p$ by Remark~\ref{rem_facts}(\ref{fact_sin}) and (\ref{fact_cos}).
Finally,
\[
	2\cdot\frac{\cos(\alpha)^4}{8\pi\sin(\alpha)^2}\cdot\frac{2\pi\sin(\alpha)}{\cos(\alpha)^4} = \frac1{2\sin(\alpha)},
	\qquad
	2\cdot\frac{\cos(\alpha)^4}{8\pi\sin(\alpha)^2}\cdot\frac{2\pi(1+3\sin(\alpha)^2)}{\cos(\alpha)^5}
	= \frac1{2\sin(\alpha)}\cdot\frac{1+3\sin(\alpha)^2}{\sin(\alpha)\cos(\alpha)},
\]
which gives the first formula. The second formula is the case $n=0$ of the first one.
\end{proof}

\begin{corollary}\label{cor_PiW2K}
For every $k\in\Ker W'(h_0)$,
\[
	\Pi\bigl[W''(h_0)[\varphi_1,k]\bigr] = \frac{(-1)^p}{\sin(\alpha)}\,(\sin . k)' .
\]
In particular $\Pi\bigl[W''(h_0)[\varphi_1,K_0]\bigr](x) = \frac{(-1)^pq}{\sin(\alpha)}\cos(qx)$, and for $n\geq1$
\[
	\Pi\bigl[W''(h_0)[\varphi_1,K_n]\bigr](x) = \frac{(-1)^pq}{2\sin(\alpha)}\Bigl((2n+1)\cos((2n+1)qx) - (2n-1)\cos((2n-1)qx)\Bigr).
\]
\end{corollary}

\begin{proof}
By Lemma~\ref{lem_PiW2},
$\Pi[W''(h_0)[\varphi_1,k]] = (-1)^p\frac{4\pi\sin(\alpha)}{\cos(\alpha)^4}\Pi[\varphi_1 . \sin . k]'$. By
Theorem~\ref{thm_ker}(1), $g = \sin . k$ is $\frac\pi q$-antiperiodic, so $\hat g[m] = 0$ for every $m$ with $q\nmid m$.
By Lemma~\ref{lem_mult} and \eqref{eq_phi1},
$\Pi[\varphi_1 . \sin . k] = \hat\varphi_1[0]\,\sin . k = \frac{\cos(\alpha)^4}{4\pi\sin(\alpha)^2}\sin . k$. For $k = K_n$ use
$\sin(t)K_n(t) = \frac12(\sin((2n+1)qt) - \sin((2n-1)qt))$ and $\sin(t)K_0(t) = \sin(qt)$.
\end{proof}

\subsection{Higher steps}

For $N\geq1$ write $\varphi_N = w_N + k_N$ with $w_N\in C$ and $k_N\in\Ker W'(h_0)$.
By Lemma~\ref{lem_kappa_structure}, for $N\geq2$ the equation $\kappa_{N+1} = 0$ reads
\begin{equation}\label{eq_main_system}
	(N+1)\,W''(h_0)[\varphi_1, k_N] + W'(h_0)[w_{N+1}] = -A_{N+1} - (N+1)\,W''(h_0)[\varphi_1, w_N],
\end{equation}
where $A_{N+1}$ depends on $\varphi_1,\dots,\varphi_{N-1}$ only, and $W'(h_0)[k_{N+1}] = 0$. So
\eqref{eq_main_system} determines the pair $(k_N, w_{N+1})$ from $\varphi_1,\dots,\varphi_{N-1}$ and $w_N$. This is
equation (17) of \cite{H}.

\begin{theorem}\label{thm_system}
For every $p$, $q$ and $N\geq0$ (indeed for every nonzero number in place of $N+1$), the map
\[
	(k, w)\mapsto (N+1)\,W''(h_0)[\varphi_1, k] + W'(h_0)[w]
\]
is a bijection from $\Ker W'(h_0)\times C$ onto the trigonometric polynomials in $Y$.
\end{theorem}

\begin{proof}
\emph{Injectivity.} Suppose that $(N+1)W''(h_0)[\varphi_1,k] + W'(h_0)[w] = 0$. Apply $\Pi$. Since
$\Pi\, W'(h_0) = 0$ (Theorem~\ref{thm_ker}(2)), Corollary~\ref{cor_PiW2K} gives $(\sin . k)' = 0$. Since
$\sin . k$ is odd, $\sin . k = 0$, so $k = 0$. Then $W'(h_0)[w] = 0$ with $w\in C$, and $w = 0$ by
Theorem~\ref{thm_ker}(3).

\emph{Surjectivity.} Let $f$ be a trigonometric polynomial in $Y$, and apply $\Pi$ to the equation $(N+1)\,W''(h_0)[\varphi_1, k] + W'(h_0)[w] = f$. By Corollary~\ref{cor_PiW2K} the equation for $k$ is
\[
	(\sin . k)' = \frac{(-1)^p\sin(\alpha)}{N+1}\,\Pi[f].
\]
By Remark~\ref{rem_facts}(\ref{fact_Pi}), $\Pi[f](x) = \sum_{m\text{ odd},\ q\mid m}\hat f_{\cos}[m]\cos(mx)$, so
\[
	\int_0^t\Pi[f](x)\,dx = \sum_{m\text{ odd},\ q\mid m}\frac{\hat f_{\cos}[m]}{m}\sin(mt).
\]
Dividing by $\sin(t)$ gives a combination of the functions $\frac{\sin(mt)}{\sin(t)}$ with $q\mid m$, which belong
to $\Ker W'(h_0)$ by \eqref{eq_W_1_modes} and Remark~\ref{rem_facts}(\ref{fact_sin}). So
\[
	k(t) = \frac{(-1)^p\sin(\alpha)}{N+1}\,\frac 1{\sin(t)}\int_0^t \Pi[f](x)\,dx\in\Ker W'(h_0).
\]
Then $f - (N+1)W''(h_0)[\varphi_1,k]$ is a trigonometric polynomial in $Y\cap\Ker\Pi$, hence in $\im W'(h_0)$, and
Proposition~\ref{prop_M} gives $w = L\bigl[f - (N+1)\,W''(h_0)[\varphi_1, k]\bigr]$.
\end{proof}

The paper \cite{H} solves \eqref{eq_main_system} with matrices. Let $M_{qn}$ be the matrix whose rows are the
coefficients of $\cos(mx)$, $m = 1,3,\dots,2qn-1$, and whose columns are $(N+1)\,W''(h_0)[\varphi_1, K_j]$,
$0\leq j\leq n-1$, and $W'(h_0)\bigl[\frac{\sin(mt)}{\sin(t)}\bigr]$, $m = 1,3,\dots,2qn-1$, $q\nmid m$. It is a square
$qn\times qn$ matrix, and it is invertible for every $p$, $q$, $n$ and $N$. For $q=3$, \cite{H} uses the
columns $W'(h_0)[\cos(2jt)]$, $3\nmid j$, instead of $W'(h_0)\bigl[\frac{\sin(mt)}{\sin(t)}\bigr]$, which gives the
matrix $M_{3n}$ of \cite{H}; for every $q$, this is an invertible change of the columns.

\subsection{The approximate solutions}

We can now construct the coefficients. Let $\varphi_1$ be given by \eqref{eq_phi1}. Since
$\Pi[W''(h_0)[\varphi_1,\varphi_1]] = 0$ by Theorem~\ref{thm_phi1}, let $w_2 = -L[W''(h_0)[\varphi_1,\varphi_1]]$. For
$N = 2,3,\dots$, let $(k_N,w_{N+1})$ be the solution of \eqref{eq_main_system} given by Theorem~\ref{thm_system},
and $\varphi_N = w_N + k_N$. By Lemma~\ref{lem_kappa_structure} and $W'(h_0)[k_N] = 0$, this gives $\kappa_1(x) = \cos(x)$
and $\kappa_N = 0$ for $N\geq2$. All $\varphi_N$ belong to $X$.

For $N\geq1$ define
\begin{equation}\label{eq_hlambdaN}
	h_{\lambda,N}(t) = t - \alpha + \sum_{n=1}^{N}\frac{(\lambda-\lambda_0)^n}{n!}\varphi_n(t).
\end{equation}
For
$1\leq n\leq N$, the derivative $\frac{\partial^n}{\partial\lambda^n}W(h_{\lambda,N})\big|_{\lambda=\lambda_0}$ is $\kappa_n$,
because by \eqref{eq_kappa} it only depends on $\varphi_1,\dots,\varphi_n$.

\section{Examples}\label{sec_examples}

For $\alpha = \frac\pi3, \frac\pi5, \frac{2\pi}5, \frac\pi7$ we computed $\varphi_1,\dots,\varphi_{15}$ by the
construction of Section~\ref{sec_approx}, in exact arithmetic.

Below we list $\varphi_n$ for $n\leq5$ when $\alpha = \frac\pi3$, and for $n\leq3$ when
$\alpha = \frac\pi5, \frac\pi7$, with their exact coefficients. For $\alpha = \frac\pi3$, $\varphi_2$ agrees with \cite[Section 5]{H}.

\begingroup
\allowdisplaybreaks
\medskip\noindent For $\alpha = \frac\pi3$:
\begin{align*}
	\varphi_{1}(t) ={}& \frac{1}{\pi}\Bigl(\frac{1}{48} + \frac{1}{12}\cos(2t)\Bigr), \\[4pt]
	\varphi_{2}(t) ={}& \frac{1}{\pi^2}\Bigl(\frac{1\sqrt3}{128} - \frac{1\sqrt3}{216}\cos(2t) + \frac{1\sqrt3}{108}\cos(4t)\Bigr), \\[4pt]
	\varphi_{3}(t) ={}& \frac{1}{\pi^3}\Bigl(-\frac{41}{10368} + \frac{35}{1296}\cos(2t) - \frac{49}{10368}\cos(4t) + \frac{49}{10368}\cos(6t) \\
	&  - \frac{67}{10368}\cos(8t)\Bigr), \\[4pt]
	\varphi_{4}(t) ={}& \frac{1}{\pi^4}\Bigl(\frac{8513\sqrt3}{995328} - \frac{479\sqrt3}{31104}\cos(2t) \\
	&  + \frac{293\sqrt3}{20736}\cos(4t) - \frac{101\sqrt3}{31104}\cos(6t) + \frac{755\sqrt3}{93312}\cos(8t) \\
	&  - \frac{67\sqrt3}{93312}\cos(10t)\Bigr), \\[4pt]
	\varphi_{5}(t) ={}& \frac{1}{\pi^5}\Bigl(-\frac{126461}{5971968} + \frac{125035}{1492992}\cos(2t) - \frac{86915}{2239488}\cos(4t) \\
	&  + \frac{138595}{4478976}\cos(6t) - \frac{159805}{4478976}\cos(8t) + \frac{1757}{4478976}\cos(10t) \\
	&  - \frac{22445}{4478976}\cos(12t) + \frac{22445}{4478976}\cos(14t)\Bigr).
\end{align*}

\medskip\noindent For $\alpha = \frac\pi5$, using $\cos(\frac\pi5) = \frac{1+\sqrt5}4$:
\begin{align*}
	\varphi_{1}(t) ={}& \frac{1}{\pi}\Bigl(\frac{1}{160}\bigl(25 + 11\sqrt{5}\bigr) + \frac{1}{40}\bigl(25 + 11\sqrt{5}\bigr)\cos(2t) + \frac{1}{40}\bigl(25 + 11\sqrt{5}\bigr)\cos(4t)\Bigr), \\[4pt]
	\varphi_{2}(t) ={}& \frac{1}{\pi^2}\Bigl(\frac{1}{4800}\bigl(24220 + 10833\sqrt{5}\bigr)\sin(\tfrac\pi5) \\
	&  + \frac{1}{600}\bigl(3280 + 1467\sqrt{5}\bigr)\sin(\tfrac\pi5)\cos(2t) \\
	&  + \frac{1}{1200}\bigl(3965 + 1773\sqrt{5}\bigr)\sin(\tfrac\pi5)\cos(4t) \\
	&  - \frac{1}{400}\bigl(405 + 181\sqrt{5}\bigr)\sin(\tfrac\pi5)\cos(6t) - \frac{1}{100}\bigl(530 + 237\sqrt{5}\bigr)\sin(\tfrac\pi5)\cos(8t)\Bigr), \\[4pt]
	\varphi_{3}(t) ={}& \frac{1}{\pi^3}\Bigl(\frac{1}{76800}\bigl(1625769 + 727067\sqrt{5}\bigr) + \frac{1}{19200}\bigl(482433 + 215749\sqrt{5}\bigr)\cos(2t) \\
	&  - \frac{1}{19200}\bigl(161121 + 72059\sqrt{5}\bigr)\cos(4t) + \frac{1}{1600}\bigl(64287 + 28750\sqrt{5}\bigr)\cos(6t) \\
	&  + \frac{1}{3200}\bigl(37170 + 16623\sqrt{5}\bigr)\cos(8t) + \frac{1}{3200}\bigl(16641 + 7442\sqrt{5}\bigr)\cos(10t) \\
	&  + \frac{1}{3200}\bigl(131521 + 58818\sqrt{5}\bigr)\cos(12t) - \frac{1}{3200}\bigl(7404 + 3311\sqrt{5}\bigr)\cos(14t)\Bigr).
\end{align*}

For $\alpha = \frac{2\pi}5$ the formulas are obtained from those for $\alpha = \frac\pi5$ by replacing $\sqrt5$ with
$-\sqrt5$ and $\sin(\frac\pi5)$ with $-\sin(\frac{2\pi}5)$.

\medskip\noindent For $\alpha = \frac\pi7$:
\begin{align*}
	\varphi_{1}(t) ={}& \frac{1}{\pi}\Bigl(\frac{1}{28}\bigl(-3 + 8\cos(\tfrac\pi7) + 25\cos(\tfrac\pi7)^2\bigr) + \frac{1}{7}\bigl(-3 + 8\cos(\tfrac\pi7) + 25\cos(\tfrac\pi7)^2\bigr)\cos(2t) \\
	&  + \frac{1}{7}\bigl(-3 + 8\cos(\tfrac\pi7) + 25\cos(\tfrac\pi7)^2\bigr)\cos(4t) + \frac{1}{7}\bigl(-3 + 8\cos(\tfrac\pi7) + 25\cos(\tfrac\pi7)^2\bigr)\cos(6t)\Bigr), \\[4pt]
	\varphi_{2}(t) ={}& \frac{1}{\pi^2}\Bigl(\frac{1}{1344}\bigl(-39953 + 115532\cos(\tfrac\pi7) + 287684\cos(\tfrac\pi7)^2\bigr)\sin(\tfrac\pi7) \\
	&  + \frac{1}{84}\bigl(-3781 + 10924\cos(\tfrac\pi7) + 27268\cos(\tfrac\pi7)^2\bigr)\sin(\tfrac\pi7)\cos(2t) \\
	&  + \frac{1}{168}\bigl(-6071 + 17540\cos(\tfrac\pi7) + 43784\cos(\tfrac\pi7)^2\bigr)\sin(\tfrac\pi7)\cos(4t) \\
	&  + \frac{1}{168}\bigl(-6059 + 17486\cos(\tfrac\pi7) + 43784\cos(\tfrac\pi7)^2\bigr)\sin(\tfrac\pi7)\cos(6t) \\
	&  + \frac{1}{56}\bigl(1085 - 3110\cos(\tfrac\pi7) - 7936\cos(\tfrac\pi7)^2\bigr)\sin(\tfrac\pi7)\cos(8t) \\
	&  + \frac{1}{14}\bigl(568 - 1636\cos(\tfrac\pi7) - 4119\cos(\tfrac\pi7)^2\bigr)\sin(\tfrac\pi7)\cos(10t) \\
	&  + \frac{1}{7}\bigl(305 - 882\cos(\tfrac\pi7) - 2196\cos(\tfrac\pi7)^2\bigr)\sin(\tfrac\pi7)\cos(12t)\Bigr), \\[4pt]
	\varphi_{3}(t) ={}& \frac{1}{\pi^3}\Bigl(\frac{1}{75264}\bigl(-81380717 + 235200060\cos(\tfrac\pi7) + 586558576\cos(\tfrac\pi7)^2\bigr) \\
	&  + \frac{1}{18816}\bigl(-27523099 + 79522110\cos(\tfrac\pi7) + 198478292\cos(\tfrac\pi7)^2\bigr)\cos(2t) \\
	&  + \frac{1}{18816}\bigl(-13463467 + 38891322\cos(\tfrac\pi7) + 97127720\cos(\tfrac\pi7)^2\bigr)\cos(4t) \\
	&  + \frac{1}{9408}\bigl(-4746755 + 13706856\cos(\tfrac\pi7) + 34265848\cos(\tfrac\pi7)^2\bigr)\cos(6t) \\
	&  + \frac{1}{1568}\bigl(175713 - 507138\cos(\tfrac\pi7) - 1269584\cos(\tfrac\pi7)^2\bigr)\cos(8t) \\
	&  + \frac{1}{6272}\bigl(6524197 - 18850410\cos(\tfrac\pi7) - 47047552\cos(\tfrac\pi7)^2\bigr)\cos(10t) \\
	&  + \frac{1}{6272}\bigl(11233031 - 32479962\cos(\tfrac\pi7) - 80894956\cos(\tfrac\pi7)^2\bigr)\cos(12t) \\
	&  + \frac{1}{6272}\bigl(544013 - 1580710\cos(\tfrac\pi7) - 3883060\cos(\tfrac\pi7)^2\bigr)\cos(14t) \\
	&  + \frac{1}{6272}\bigl(-10359751 + 29948234\cos(\tfrac\pi7) + 74635964\cos(\tfrac\pi7)^2\bigr)\cos(16t) \\
	&  + \frac{1}{6272}\bigl(-10571849 + 30553038\cos(\tfrac\pi7) + 76201460\cos(\tfrac\pi7)^2\bigr)\cos(18t) \\
	&  + \frac{1}{896}\bigl(81883 - 236534\cos(\tfrac\pi7) - 590708\cos(\tfrac\pi7)^2\bigr)\cos(20t)\Bigr).
\end{align*}
\endgroup

\begin{figure}[ht]
\centering
\begin{minipage}{0.48\textwidth}\centering
	\includegraphics[width=0.9\textwidth]{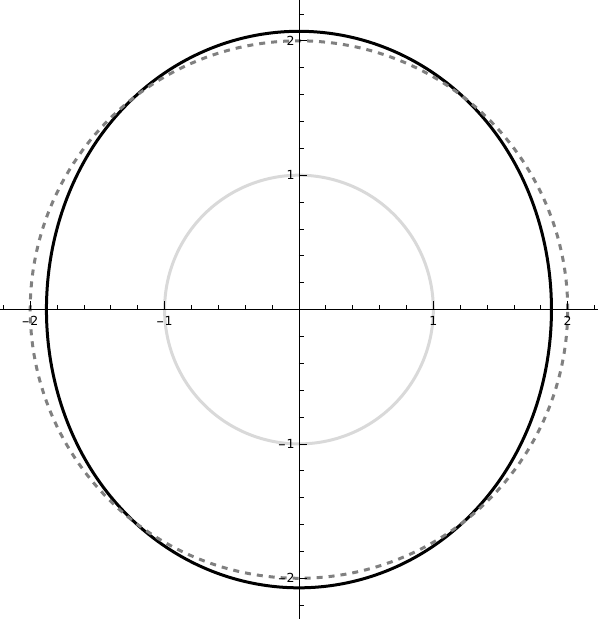}\\[2pt]
	{\small $\alpha = \frac\pi3$}
\end{minipage}\hfill
\begin{minipage}{0.48\textwidth}\centering
	\includegraphics[width=0.9\textwidth]{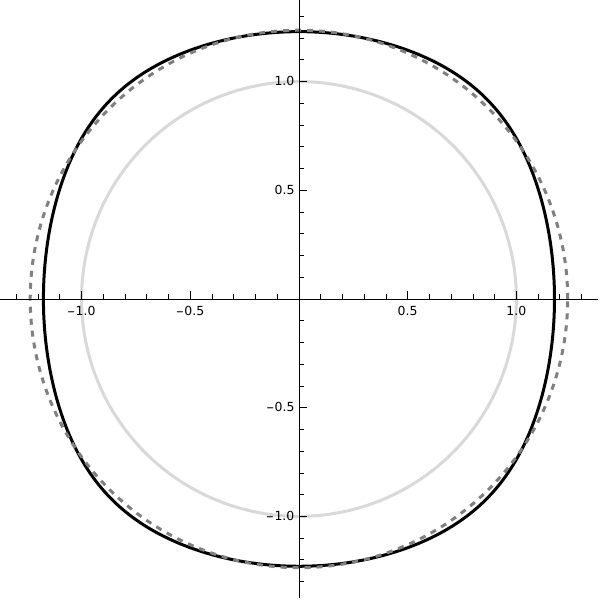}\\[2pt]
	{\small $\alpha = \frac\pi5$}
\end{minipage}\\[10pt]
\begin{minipage}{0.48\textwidth}\centering
	\includegraphics[width=0.9\textwidth]{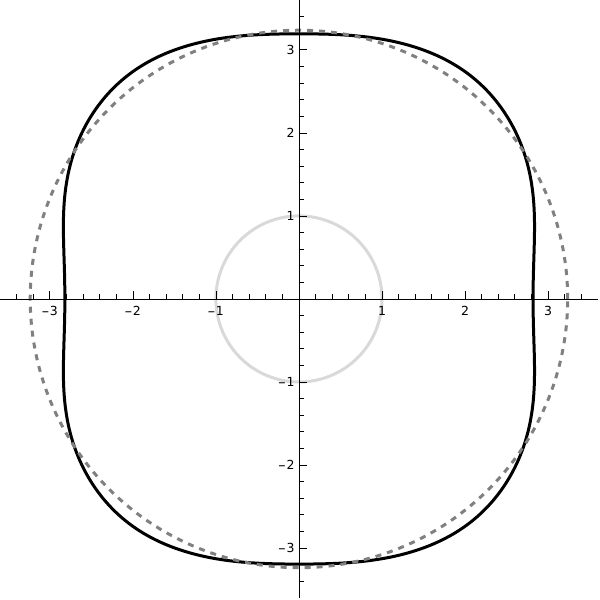}\\[2pt]
	{\small $\alpha = \frac{2\pi}5$}
\end{minipage}\hfill
\begin{minipage}{0.48\textwidth}\centering
	\includegraphics[width=0.9\textwidth]{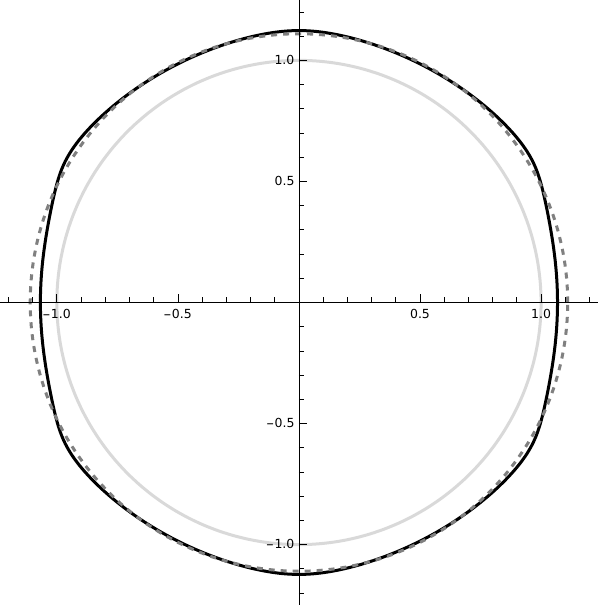}\\[2pt]
	{\small $\alpha = \frac\pi7$}
\end{minipage}
\caption{The curve $t\mapsto\cos(t-h_{\lambda,N}(t))^{-1}(\cos(t),\sin(t))$ for $N=15$ and $\lambda = 1.05\,\lambda_0$ (solid), the
circle of radius $\cos(\alpha)^{-1}$ (dashed) and the unit circle (grey).}
\label{fig_meridians}
\end{figure}

Figure~\ref{fig_meridians} shows some of these examples, together with the circles of radius $\cos(\alpha)^{-1}$.

\FloatBarrier

\section{Error estimates}\label{sec_error}

For $\eta>0$ let $S_\eta = \{z\in\C : |\im(z)|\leq\eta\}$, and let $B_r(\lambda_0)\subseteq\C$ be the open disc of
radius $r$ around $\lambda_0$.

The next proposition was proven in \cite[Proposition 1]{H} for $\alpha = \frac\pi3$, and the same proof carries
over to the present case with the necessary adaptations.

\begin{proposition}\label{prop_analytic}
Fix $N$, and let $r\in(0,1]$ satisfy
\begin{equation}\label{eq_r_condition}
	\sum_{n=1}^N\frac{r^n}{n!}\sup_{\R}|\varphi_n'| \leq \frac12,\qquad
	\sum_{n=1}^N\frac{r^n}{n!}\sup_{\R}|\varphi_n| \leq \frac{\pi-2\alpha}{4}.
\end{equation}
Then there exists $\eta>0$ such that $W(h_{\lambda,N})(x)$ extends to a holomorphic function of
$(\lambda,x)\in B_r(\lambda_0)\times S_\eta$, and
\[
	|W(h_{\lambda,N})(x)| \leq c
\]
there, where $c$ depends only on $\alpha$.
\end{proposition}

\begin{proposition}\label{prop_gap}
For every $N$ there exists $r_N>0$ such that, for real $\lambda\in(\lambda_0-r_N,\lambda_0+r_N)$, $h_{\lambda,N}$
defines a symmetric convex body of revolution $K_{\lambda,N}$ containing $\B_4$ in its interior, and
\[
	|R(K_{\lambda,N}) - r(K_{\lambda,N})| \geq \frac{\cos(\alpha)^2}{2\pi\sin(\alpha)}\,|\lambda-\lambda_0| .
\]
\end{proposition}

\begin{proof}
For real $\lambda$, $t - h_{\lambda,N}(t) = \alpha - \sum_{n=1}^N\frac{(\lambda-\lambda_0)^n}{n!}\varphi_n(t)$, which is
as close as we want to $\alpha$ in $C^2$ if $|\lambda-\lambda_0|$ is small. By \cite[Lemma 1(f)]{H} (see
Section~\ref{sec_param}), for $r_N$ small $h_{\lambda,N}$ defines a symmetric convex body of revolution
$K_{\lambda,N}$, containing $\B_4$ in its interior, whose profile has radial function
\[
	\rho(t) = \frac1{\cos(t-h_{\lambda,N}(t))}.
\]
Since $K_{\lambda,N}$ is symmetric with respect to the origin, $R(K_{\lambda,N})\geq\max\rho$ and
$r(K_{\lambda,N})\leq\min\rho$. Indeed, if $K\subseteq B(z,R)$ then $K\subseteq B(-z,R)$, and
$B(z,R)\cap B(-z,R)\subseteq B(0,R)$ because $|y|^2 = \frac12(|y-z|^2+|y+z|^2) - |z|^2$; and if $B(z,r)\subseteq K$,
then $B(-z,r)\subseteq K$ and $B(0,r)\subseteq K$ by convexity. Hence
\[
	|R(K_{\lambda,N}) - r(K_{\lambda,N})| \geq |\rho(0) - \rho(\tfrac\pi2)| .
\]
By \eqref{eq_phi1},
\[
	\varphi_1(0) - \varphi_1(\tfrac\pi2) = \frac{\cos(\alpha)^4}{4\pi\sin(\alpha)^2}\cdot4\sum_{j=1}^{(q-1)/2}(1 - (-1)^j)
	\geq \frac{2\cos(\alpha)^4}{\pi\sin(\alpha)^2},
\]
because the sum contains the term $j=1$, which equals $2$, and no negative terms. Let
$\psi(t) = t - h_{\lambda,N}(t)$. Choosing $r_N$ smaller if necessary,
\[
	|\psi(0) - \psi(\tfrac\pi2)| \geq \frac12|\lambda-\lambda_0|\,\bigl(\varphi_1(0)-\varphi_1(\tfrac\pi2)\bigr)
	\geq \frac{\cos(\alpha)^4}{\pi\sin(\alpha)^2}|\lambda-\lambda_0| ,
\]
since the terms with $n\geq2$ are of order $|\lambda-\lambda_0|^2$. By the mean value theorem,
$\rho(0) - \rho(\frac\pi2) = \frac{\sin(\xi)}{\cos(\xi)^2}(\psi(0) - \psi(\frac\pi2))$ for some $\xi$ between
$\psi(0)$ and $\psi(\frac\pi2)$. Choosing $r_N$ smaller if necessary, $\xi$ is so close to $\alpha$ that
$\frac{\sin(\xi)}{\cos(\xi)^2}\geq\frac{\sin(\alpha)}{2\cos(\alpha)^2}$. Combining,
\[
	|\rho(0)-\rho(\tfrac\pi2)| \geq \frac{\sin(\alpha)}{2\cos(\alpha)^2}\cdot\frac{\cos(\alpha)^4}{\pi\sin(\alpha)^2}|\lambda-\lambda_0|
	= \frac{\cos(\alpha)^2}{2\pi\sin(\alpha)}|\lambda-\lambda_0| .\qedhere
\]
\end{proof}

\begin{proposition}\label{prop_error}
For every $N$ there exists $r_N\in(0,1]$ such that, for all real $x$ and all $\lambda\in B_{r_N}(\lambda_0)$,
\[
	|W(h_{\lambda,N})(x) - \lambda\cos(x)| \leq c\left|\frac{\lambda-\lambda_0}{r_N}\right|^{N+1},
\]
where $c$ depends only on $\alpha$.
\end{proposition}

\begin{proof}
Let $r_N$ satisfy \eqref{eq_r_condition}, and fix a real $x$. By Proposition~\ref{prop_analytic},
$f(\lambda) = W(h_{\lambda,N})(x) - \lambda\cos(x)$ is holomorphic on $B_{r_N}(\lambda_0)$, and
$|f(\lambda)|\leq c + \lambda_0 + 1$ there. We have $W(h_{\lambda_0,N})(x) = W(h_0)(x) = \lambda_0\cos(x)$, and by the end of Section~\ref{sec_approx} the
derivatives of $W(h_{\lambda,N})$ with respect to $\lambda$ at $\lambda_0$ of orders $1,\dots,N$ are
$\kappa_1(x) = \cos(x)$ and $\kappa_n = 0$ ($2\leq n\leq N$), so $f$ vanishes to order $N+1$ at $\lambda_0$. Hence $g(\lambda) = f(\lambda)/(\lambda-\lambda_0)^{N+1}$
is holomorphic on $B_{r_N}(\lambda_0)$. By the maximum modulus principle on the circles $|\lambda-\lambda_0| = s$,
$s\to r_N$, we get $|g|\leq(c+\lambda_0+1)r_N^{-N-1}$, which is the claim with the constant $c+\lambda_0+1$.
\end{proof}

\begin{proof}[Proof of Theorem~\ref{thm_main}]
Take $r_N$ smaller than the values given by Propositions~\ref{prop_gap} and \ref{prop_error}, and for real
$\lambda\in(\lambda_0-r_N,\lambda_0+r_N)$ let $K_{\lambda,N}$ be the body of Proposition~\ref{prop_gap}. Part (2) is
Proposition~\ref{prop_gap}. For $\lambda = \lambda_0$, $h_{\lambda_0,N} = h_0$ and $\rho\equiv\cos(\alpha)^{-1}$, which is
part (3).

For part (1), let $\varepsilon = \sup_x|W(h_{\lambda,N})(x) - \lambda\cos(x)|$. By \eqref{eq_area},
\[
	\frac{d}{dx}\bigl(\sin(x)(A_{K_{\lambda,N}}(x) - \lambda)\bigr) = W(h_{\lambda,N})(x) - \lambda\cos(x)
\]
on $(0,\pi)$, and $\sin(x)(A_{K_{\lambda,N}}(x) - \lambda)$ tends to $0$ at $x=0$ and at $x=\pi$, since
$A_{K_{\lambda,N}}$ is bounded. Integrating from $0$, for $x\in(0,\frac\pi2]$,
\[
	|A_{K_{\lambda,N}}(x) - \lambda| \leq \frac{x}{\sin(x)}\,\varepsilon \leq \frac\pi2\,\varepsilon,
\]
and integrating from $\pi$, the same bound holds for $x\in[\frac\pi2,\pi)$. Proposition~\ref{prop_error} gives
$\varepsilon\leq c\left|\frac{\lambda-\lambda_0}{r_N}\right|^{N+1}$.
\end{proof}

\section{Counterexamples at the angles $\frac\pi5$, $\frac{2\pi}5$ and $\frac\pi7$}\label{sec_counterexamples}

In \cite{H2} a counterexample to the Barker--Larman problem in dimension $4$ is obtained from the case
$\alpha = \frac\pi3$, by a computer-assisted proof. We follow the same method for the angles
$\alpha = \frac\pi5, \frac{2\pi}5, \frac\pi7$, and we keep the notation of \cite{H2}. The chord map
$T(t) = -h^{-1}(-h(t))$ of the ball of radius $\cos(\alpha)^{-1}$ is the rotation by $-2\alpha$, with rotation number
$-\frac pq$. One fixes an irrational number $\nu$ close to $\frac pq$, and looks for a parametrization
$\theta\mapsto\Theta(\theta)$ of the meridian curve in which $T$ becomes the rotation by $-2\pi\nu$. The unknowns are
$\Theta(\theta)$, $\Psi(\theta) = \psi(\Theta(\theta))$ and $\lambda$, and they satisfy the equations (E1)--(E2) of
\cite[Section 3]{H2}. The a posteriori theorem \cite[Theorem A]{H2} gives an exact solution near an approximate one
that satisfies the explicit inequalities (A1)--(A4), and \cite[Proposition 3.6]{H2} gives a convex body from an exact
solution that satisfies the conditions (G1)--(G4).

The proof of \cite[Theorem A]{H2} uses $\nu$ only through \cite[Lemma 5.2]{H2}, the bound
$|1 - e^{-2\pi i k\nu}|\geq\frac1{13|k|}$ for every integer $k\neq0$, and the proof of that lemma only uses that every
partial quotient of the continued fraction of $\nu$ is at most $50$. Every other occurrence of $\nu$ in
\cite[Sections 4--9]{H2} (translations by $-2\pi\nu$, the symmetry $\theta\mapsto2\pi\nu-\theta$, and
$x(\theta) = \theta - \pi\nu + {}$a periodic function) holds for every irrational $\nu$. So \cite[Theorem A]{H2} holds as
stated for every $\nu$ whose partial quotients are at most $50$. We take
\[
	\nu = [0;5,20,1,1,1,\dots],\qquad \nu = [0;2,1,1,40,1,1,1,\dots],\qquad \nu = [0;7,25,1,1,1,\dots]
\]
for $\alpha = \frac\pi5$, $\frac{2\pi}5$ and $\frac\pi7$, respectively; these numbers are $0.198078588976\dots$,
$0.399029550996\dots$ and $0.142064927899\dots$.

\begin{theorem}\label{thm_counterexamples}
For $\alpha = \frac\pi5, \frac{2\pi}5, \frac\pi7$ there is a convex body of revolution $K\subseteq\R^4$, symmetric with
respect to the origin and containing $\B_4$ in its interior, which is not a ball, and such that every hyperplane
tangent to $\B_4$ meets $K$ in a set of $3$-dimensional volume $\lambda^*$, where
\begin{align*}
	\alpha = \tfrac\pi5:&\quad \lambda^* = 1.66995105558592050185968631193\dots,
		&\lambda^*-\lambda_0 = 0.0634843414636\dots,\\
	\alpha = \tfrac{2\pi}5:&\quad \lambda^* = 125.705370122024919376841404523\dots,
		&\lambda^*-\lambda_0 = 3.59276578711\dots,\\
	\alpha = \tfrac\pi7:&\quad \lambda^* = 0.477526695926740771211761514556\dots,
		&\lambda^*-\lambda_0 = 0.00970605680466\dots.
\end{align*}
The radial function of $K$ takes its values in $[1.18750, 1.25707]$, $[2.98547, 3.33121]$ and $[1.09167, 1.11688]$,
respectively.
\end{theorem}

\begin{proof}
The approximate solutions were found as in \cite[Section 10]{H2}. We evaluated the series \eqref{eq_series},
truncated after $25$ terms, at the value of $\lambda$ for which the chord map has rotation number $-\nu$; we computed
$\Theta$ from orbits of $T$ with weighted Birkhoff averages, put $\Psi(\theta) = \psi(\Theta(\theta))$, and refined
the result by Newton's method in $450$--$950$-bit arithmetic. The approximate solutions $(\bar\Theta,\bar\Psi,\bar\lambda)$
are trigonometric polynomials of degree $280$, $580$ and $560$, whose coefficients are exact decimal numbers with
$100$ significant digits. This part is not used in the proof.

We verified (A1)--(A4) and (G1)--(G4) in ball arithmetic, following the operations of \cite[Section 10]{H2}, with
products truncated at degree $560$, $1160$ and $1120$. The results are:
\begin{center}
\begin{tabular}{lccc}
 & $\alpha = \frac\pi5$ & $\alpha = \frac{2\pi}5$ & $\alpha = \frac\pi7$\\[2pt]
\hline
(A1) $M$ & $2.13$ & $3.86$ & $4.27$\\
(A2) $L$ & $1.67$ & $126$ & $1$\\
(A3) $\bar\tau$ & $-0.185579515346\dots$ & $-0.00179443142821\dots$ & $-0.470887251661\dots$\\
(A3) $q$ & $0.1855$ & $0.00179$ & $0.47$\\
(A4) $\bar\varepsilon\leq$ & $1.2\cdot10^{-54}$ & $3.8\cdot10^{-76}$ & $5.4\cdot10^{-54}$\\
(A4) bound $\geq$ & $2.8\cdot10^{-40}$ & $3.4\cdot10^{-58}$ & $1.8\cdot10^{-48}$\\
$|\lambda^*-\bar\lambda|\leq$ & $1.9\cdot10^{-46}$ & $5.7\cdot10^{-62}$ & $5.4\cdot10^{-44}$\\
(G1) $\geq$ & $0.7832$ & $0.9551$ & $0.7682$\\
(G2) $\Psi^*\in$ & $[0.56962, 0.65096]$ & $[1.22923, 1.26591]$ & $[0.41274, 0.46158]$\\
(G3) $\geq$ & $0.6944$ & $0.1004$ & $0.6792$\\
(G4) $\bar\Psi(0)-\bar\Psi(\frac\pi2)$ & $-0.05265\dots$ & $-0.02464\dots$ & $-0.04468\dots$
\end{tabular}
\end{center}
Here the bound in (A4) is $q^2(5/256)^6/(4.4\cdot10^{16}L^3M^{32})$, and in (G4) $|\bar\Psi(0)-\bar\Psi(\frac\pi2)|$ is
much larger than $2d_0$, where $d_0\leq4\cdot10^{-35}$ in the three cases. By \cite[Theorem A]{H2} there is an exact
solution $(\Theta^*,\Psi^*,\lambda^*)$ of (E1)--(E2), and by \cite[Proposition 3.6]{H2} it defines a body $K$ with the
stated properties. Its radial function is $\cos(\Psi^*(\theta))^{-1}$, which lies in the stated intervals by (G2).
\end{proof}

The same program, applied to an approximate solution for $\alpha = \frac\pi3$ with the rotation number of \cite{H2},
reproduces the bounds printed in \cite[Section 10]{H2}: the fifteen norms of (A1) to all printed digits,
$\bar\tau = -0.014419416641133019466\dots$, the bound $2.37106\cdot10^{-46}$ of (A4), and the bounds of (G1)--(G4).
The programs, the coefficients of $(\bar\Theta,\bar\Psi,\bar\lambda)$ and the output of the verification are
available as ancillary files of the arXiv version of this paper; they need only Python, python-flint and NumPy.

The result is consistent with \cite{HR}. The set of volumes for which \cite{HR} proves that the body is a ball is
contained in $(8\omega_3,\infty)$, where $8\omega_3 = \frac{32\pi}3 = 33.51\dots$ \cite[Definition 8]{HR}. For
$\alpha = \frac\pi5$ and $\frac\pi7$ we have $\lambda^*<8\omega_3$. For $\alpha = \frac{2\pi}5$ we have
$\lambda^*>8\omega_3$, but already the condition $C(\lambda^*,2)$ of \cite[Definition 7]{HR} fails, so $\lambda^*$ is
not in that set.

\section{Concluding remarks}\label{sec_remarks}

\subsection{Convergence of the power series}

As in \cite[Section 6.1]{H}, if the series \eqref{eq_series} converged for $\lambda$ near $\lambda_0$, it would give
a counterexample to the Barker--Larman problem in dimension $4$ at the angle $\alpha$. What is missing is a lower
bound for $r_N$ that does not depend on $N$. The linear system \eqref{eq_main_system} is invertible for every $p$,
$q$ and $N$ (Theorem~\ref{thm_system}), but its right-hand side contains $(N+1)\,W''(h_0)[\varphi_1,w_N]$, which by
\eqref{eq_W_2} involves the derivative of $w_N$. An estimate of the coefficients $\varphi_N$ has to deal with this
loss of one derivative at each order.

\subsection{The choice of the angle}

The angles $\alpha = \frac{p\pi}q$ with $q$ odd are exactly the angles for which $W'(h_0)$ has a nontrivial
kernel (Theorem~\ref{thm_ker} and the remark after it). For irrational $\frac\alpha\pi$ the kernel is trivial,
but the coefficients $\sin(m\alpha)$ in \eqref{eq_W_1_modes} accumulate at $0$, which is the small-divisor problem
discussed in \cite[Section 6.3]{H}. For $\alpha = \frac{p\pi}q$ with $q$ odd there are no small divisors: if $q\nmid m$, then
$|\sin(m\alpha)|\geq\sin(\frac\pi q)$. The kernel of $W'(h_0)$ depends only on $q$, while $\varphi_1$ and the
coefficients in Theorem~\ref{thm_W2K} depend on $p$ through $\alpha$ and the sign $(-1)^p$.

\end{document}